\documentclass[11pt]{amsart}
\usepackage[a4paper,margin=28mm]{geometry}
\usepackage{amsmath,amssymb,amsthm}
\numberwithin{equation}{section}
\usepackage[T1]{fontenc}
\usepackage{lmodern}
\usepackage[colorlinks=true,linkcolor=blue,citecolor=blue,urlcolor=blue]{hyperref}
\usepackage{attachfile2}
\newtheorem{theorem}{Theorem}[section]
\newtheorem{lemma}[theorem]{Lemma}

\newtheorem{corollary}[theorem]{Corollary}
\theoremstyle{remark}
\newtheorem{remark}[theorem]{Remark}
\newcommand{\C}{\mathbb C}
\newcommand{\R}{\mathbb R}
\newcommand{\HH}{\mathcal H}
\newcommand{\dist}{\operatorname{dist}}
\newcommand{\diam}{\operatorname{diam}}
\newcommand{\CC}{\mathcal C}
\title[Analytic capacity under holomorphic motions]{Analytic capacity under holomorphic motions\\ and an application to Julia sets}
\author[W.-H. Ai]{Wen-hui Ai}
\address{Key Laboratory of Computing and Stochastic Mathematics (Ministry of Education), School of Mathematics and Statistics, Hunan Normal University, Changsha, Hunan 410081, P. R. China.}
\email{awhxyz123@163.com}

\makeatletter
\@namedef{subjclassname@2020}{\textup{2020} Mathematics Subject Classification}
\makeatother
\thanks{The research is supported in part by the NNSF of China (Nos. 12371072 and 12201206), the Hunan Provincial NSF (Nos. 2024JJ6301 and 2024JJ3023)}

\begin{document}
\begin{abstract}
Analytic capacity is continuous at a compact $s$-Ahlfors regular set, $1<s<2$, under every holomorphic motion fixing infinity. The lower bound follows by approximating near-extremal functions by Cauchy transforms of measures that retain superlinear growth under the motion. For rational Julia sets of finite positive length, we prove that the radial part is purely $1$-unrectifiable unless the Julia set lies in a generalized circle. Consequently, for Cantor Julia sets with non-recurrent Julia critical points, analytic capacity vanishes exactly in Hausdorff dimension at most one. This answers a question of Ransford, Younsi and Ai and gives continuity throughout the escape locus of each unicritical polynomial family.
\end{abstract}
\maketitle

\section{Introduction and main results}

Write $\widehat\C=\C\cup\{\infty\}$ for the Riemann sphere. The analytic capacity of a compact set $E\subset\C$ is
\[
 \gamma(E):=\sup\{|g'(\infty)|:g\in H^\infty(\widehat\C\setminus E),
                         \|g\|_\infty\leq1\},
 \qquad
 g'(\infty):=\lim_{z\to\infty}z\bigl(g(z)-g(\infty)\bigr).
\]
Suppose that $E$ moves by a holomorphic motion $h$ fixing infinity. Even though $h_\lambda(E)$ tends to $E$ in Hausdorff distance as $\lambda\to0$, its analytic capacity can be discontinuous there, as Ransford, Younsi and Ai showed in \cite{RYA}. Younsi obtained a discontinuity example for continuous analytic capacity as well \cite{YounsiMotion}. We give a geometric condition on the base set which ensures continuity of analytic capacity.

A compact plane set $E$ of positive diameter is $s$-Ahlfors regular if it supports a finite positive measure $\sigma$ such that $c r^s\leq\sigma(B(x,r))\leq C r^s$ for every $x\in E$ and $0<r\leq\diam E$, with $0<c\leq C<\infty$. Write $\mathbb D$ for the unit disk. A holomorphic motion based at zero is the identity at $\lambda=0$, is injective in the spatial variable for each $\lambda$, and is holomorphic in $\lambda$ for each point of the initial set.

\begin{theorem}[Continuity at a regular set]\label{thm:regular-motion}
Let $1<s<2$, let $E\subset\C$ be a compact $s$-Ahlfors regular set, and let $h:\mathbb D\times(E\cup\{\infty\})\to\widehat\C$ be a holomorphic motion based at zero with $h_\lambda(\infty)=\infty$. Then
\[
 \lim_{\lambda\to0}\gamma(h_\lambda(E))=\gamma(E).
\]
\end{theorem}

Only the base set is assumed regular. Upper semicontinuity follows from normal families. For the reverse inequality we approximate the extremal derivative at infinity by the total mass of a complex measure $\nu$ supported on $E$. The approximation must achieve two bounds at once: its Cauchy transform has norm at most one, and $|\nu|(B(z,r))\leq A r^s$. Classical bounded approximation gives continuous near-extremal functions \cite{GG,Davie,Uy}. Garnett's local capacity criterion \cite[Chapter~V, Theorem~2.5]{Garnett} supplies the growth-controlled approximation on a regular set (Lemma~\ref{lem:approximation}). Under a small motion the exponent may decrease, but stays above one. Lemma~\ref{lem:transport} then controls the norm of the transported transform, while its derivative at infinity remains $\nu(\C)$.

We apply the theorem to Julia sets. For a compact plane set $E$, vanishing analytic capacity is equivalent to removability for bounded holomorphic functions. Capacity vanishes if $\dim_H E<1$ and is positive if $\dim_H E>1$ \cite{Tolsa,YounsiRem}. At dimension one the answer depends on the geometry of $E$. This is precisely the case left over when Theorem~\ref{thm:regular-motion} is applied in the escaping polynomial families below.

Let $f:\widehat\C\to\widehat\C$ be a rational map of degree at least two, and write $f^n$ for its $n$th iterate, with $f^0=\mathrm{id}$. Its Fatou set $F(f)$ consists of the points having a neighborhood on which $\{f^n:n\geq0\}$ is normal, and its Julia set is
\begin{equation}\label{eq:julia-definition}
 J(f):=\widehat\C\setminus F(f).
\end{equation}
Normality is understood in the spherical metric: every sequence has a subsequence converging locally uniformly to a meromorphic function or the constant $\infty$. For a polynomial $p$ of degree at least two, its filled Julia set and Julia set satisfy
\begin{equation}\label{eq:filled-julia}
 K(p):=\{z\in\C:\sup_{n\geq0}|p^n(z)|<\infty\},
 \qquad J(p)=\partial K(p).
\end{equation}
Moreover, $J(p)$ is connected if and only if all finite critical points of $p$ have bounded orbits. We refer to \cite{Milnor} for these facts.

For each fixed integer $d\geq2$, put $f_{d,c}(z)=z^d+c$, $J_{d,c}=J(f_{d,c})$, and define the Multibrot set
\begin{equation}\label{eq:multibrot}
 M_d:=\{c\in\C:\sup_{n\geq0}|f_{d,c}^n(0)|<\infty\}
     =\{c\in\C:J_{d,c}\text{ is connected}\}.
\end{equation}
The equality follows from the connectedness criterion, since $0$ is the only finite critical point of $f_{d,c}$. The classical Mandelbrot set is $M=M_2$; in the quadratic case we write $f_c=f_{2,c}$ and $J_c=J_{2,c}$.

The critical case already occurs in the quadratic family. For $c\notin M$, the critical point escapes, $f_c$ is hyperbolic, and $J_c$ is a Cantor set. Ransford, Younsi and Ai \cite[Section 4(2)]{RYA} choose escaping parameters $c_n\to c_0$ such that
\[
 \dim_H J_{c_n}<1,\qquad \dim_H J_{c_0}=1,
 \qquad 0<\HH^1(J_{c_0})<\infty.
\]
Their Question~4.1 asks whether $\gamma(J_{c_0})>0$. Since $\gamma(J_{c_n})=0$, a positive answer would give another example of discontinuity of analytic capacity under a holomorphic motion. We prove that $\gamma(J_{c_0})=0$, and that capacity is in fact continuous at $c_0$ within the escaping family.

For a proper Julia set $J(f)\subsetneq\widehat\C$, we choose a M\"obius coordinate whose point at infinity is in the Fatou set. Then $J(f)$ is a compact plane set, and analytic capacity is computed in this coordinate. Its value depends on the coordinate, but its vanishing does not: removability for bounded holomorphic functions is local \cite[Proposition 2.2]{YounsiRem} and is preserved by conformal changes of coordinate. Changes between such coordinates are bi-Lipschitz on a neighborhood of the Julia set, and hence preserve finite positive length, Hausdorff dimension and pure unrectifiability. For polynomials we keep the original coordinate. We normalize $\HH^1$ so that a real interval has its usual length. A generalized circle means a circle on the sphere, including a line together with infinity.

A point $x\in J(f)$ is called \emph{radial} if there are $\varepsilon>0$ and integers $n_k\to\infty$ such that $f^{n_k}$ has a single-valued univalent inverse branch on the spherical disk $B_s(f^{n_k}(x),\varepsilon)$ taking $f^{n_k}(x)$ to $x$. Here $B_s(z,r)$ denotes the open ball in the spherical metric. Write $J_{\mathrm{rad}}(f)$ for the set of these points. This is the conical-point formulation of \cite[Definition 1.10]{U}. Lemma~\ref{lem:branches} shows that these branches shrink to $x$ after restriction and passage to a subsequence, giving the radiality formulation used in \cite{DSU}.

\begin{theorem}[Rigidity of the radial part]\label{thm:radial-part}
Let $f$ be a rational map of degree at least two, and view its proper Julia set $J$ in a plane coordinate as above. Suppose that $0<\HH^1(J)<\infty$. If $J$ is contained in no generalized circle, then
\begin{equation}\label{eq:radial-unrectifiable}
 \HH^1\bigl(J_{\mathrm{rad}}(f)\cap E\bigr)=0
 \quad\text{for every countably $1$-rectifiable set }E\subset\C.
\end{equation}
\end{theorem}

If almost every point of $J$ is radial, we obtain the following consequence.

\begin{corollary}[Finite-length radial Julia sets]\label{thm:char}
Let $f$ be a rational map of degree $d\geq2$ with a proper Julia set $J=J(f)$, in the coordinate fixed above. Suppose that
\begin{equation}\label{eq:radial-assumptions}
 0<\HH^1(J)<\infty,\qquad
 \HH^1(J\setminus J_{\mathrm{rad}}(f))=0.
\end{equation}
Then the following are equivalent:
\begin{enumerate}
\item[(a)] $\gamma(J)=0$;
\item[(b)] $J$ is purely $1$-unrectifiable;
\item[(c)] $J$ is not contained in a generalized circle.
\end{enumerate}
\end{corollary}

Here pure $1$-unrectifiability means that $\HH^1(J\cap\Gamma)=0$ for every rectifiable curve $\Gamma$. Equivalently, one can test against all countably $1$-rectifiable sets; see \cite[Chapter 15]{Mattila}. The capacity equivalence follows from the finite-length Painlev\'e theorem:
\begin{equation}\label{eq:david}
 \HH^1(E)<\infty
 \quad\Longrightarrow\quad
 \bigl[\gamma(E)=0\ \Longleftrightarrow\ E\text{ is purely }1\text{-unrectifiable}\bigr]
\end{equation}
for compact $E\subset\C$. The implication from pure unrectifiability to zero capacity is due to David \cite{David}; the reverse implication follows from the theory of Cauchy integrals on curves, including Calder\'on's work \cite{Calderon}. See \cite[Theorem 2.14]{YounsiRem} for the stated equivalence.

For $z\in\widehat\C$, put
\[
 \omega(z):=\bigcap_{N\geq0}\overline{\{f^n(z):n\geq N\}},
\]
where closures are taken in the sphere. The point $z$ is \emph{non-recurrent} if $z\notin\omega(z)$. Following \cite[Definition 4.1]{U}, call $f$ an \emph{NCP map} if every critical point in $J(f)$ is non-recurrent. No such restriction is imposed on critical points in the Fatou set, and parabolic cycles are allowed.

\begin{corollary}[Non-recurrent Julia critical points]\label{cor:ncp}
If $f$ is an NCP rational map of degree at least two and $\dim_H J(f)=1$, then the three assertions of Corollary~\ref{thm:char} are equivalent. In particular this holds for hyperbolic, subhyperbolic and geometrically finite rational maps of dimension one.
\end{corollary}

For Cantor Julia sets, the circle alternative is impossible under \eqref{eq:radial-assumptions}; see Lemma~\ref{lem:circle}.

\begin{theorem}[Cantor Julia sets]\label{thm:cantor}
Let $f$ be an NCP rational map of degree at least two whose Julia set is a Cantor set. Then
\[
 \gamma(J(f))=0\quad\Longleftrightarrow\quad\dim_H J(f)\leq1.
\]
If $\dim_H J(f)=1$, then $J(f)$ is purely $1$-unrectifiable and is contained in no generalized circle.
\end{theorem}

\begin{samepage}
\begin{corollary}[Escaping polynomials]\label{cor:polynomials}
Let $p$ be a polynomial of degree at least two whose finite critical points all escape to infinity. Then
\[
 \gamma(J(p))=0\quad\Longleftrightarrow\quad\dim_H J(p)\leq1.
\]
At dimension one, $J(p)$ is purely $1$-unrectifiable. In particular, for every integer $d\geq2$ and every $c\notin M_d$,
\[
 \gamma(J_{d,c})=0\quad\Longleftrightarrow\quad\dim_H J_{d,c}\leq1.
\]
\end{corollary}
\end{samepage}

Thus the answer to \cite[Question 4.1]{RYA} is negative. We also have the following continuity statement.

\begin{theorem}[Continuity in escaping families]\label{cor:continuity}
For every integer $d\geq2$, the function
\[
 c\longmapsto\gamma(J_{d,c})
\]
is continuous on $\C\setminus M_d$.
\end{theorem}

At an escaping parameter of dimension greater than one the Julia set is regular, so Theorem~\ref{thm:regular-motion} applies. In dimension one the Cantor criterion gives zero capacity, and upper semicontinuity suffices.

For conformal iterated function systems satisfying the separation and distortion assumptions of \cite{K}, K\"aenm\"aki's Theorem~2.1 gives analytic containment from positive intersection measure with a $C^1$ curve. Our proof adapts the approximate-tangent rescaling argument of Das, Simmons and Urba\'nski \cite[Section 5, Steps 2--3]{DSU}. Their Theorem~2.3 assumes $\HH^\delta(J\setminus J_{\mathrm{rad}})=0$, where $\delta=\dim_H J_{\mathrm{rad}}$, and compares $\delta$ with $\dim_T J$; for a Cantor set this gives no restriction at $\delta=1$. Here finite length and a positive-length radial rectifiable intersection supply the tangent point directly. Thus Theorem~\ref{thm:radial-part} does not require full radial measure or a topological-dimension assumption.

For escaping unicritical polynomials, a sufficiently high iterate has contracting inverse branches on a common neighborhood of the Julia set. Thus \cite{K} also supplies the local analytic containment needed for that application. The rational-map formulation above allows non-uniform radial returns and does not require such an iterated function system.

We use the rigidity theorem stated in \cite[Theorem 2]{BE}: if a nonempty relatively open Julia subset is contained in a smooth curve, then the whole Julia set is contained in a generalized circle. Hamilton's example of a Cantor Julia set contained in a rectifiable curve but in no generalized circle \cite{Ha2} shows why a smooth containing curve is needed.

Section~\ref{sec:continuity} proves Theorem~\ref{thm:regular-motion}. Section~\ref{sec:radial} treats the radial part of a finite-length Julia set. Section~\ref{sec:cantor} proves the Cantor criterion and combines the two arguments on the escape locus.

\section{Transport of near-extremal Cauchy transforms}\label{sec:continuity}

Write $d_H$ for the Hausdorff distance between nonempty compact plane sets. Analytic capacity is upper semicontinuous for this distance:
\begin{equation}\label{eq:usc}
 d_H(E_n,E)\longrightarrow0
 \quad\Longrightarrow\quad
 \limsup_n\gamma(E_n)\leq\gamma(E).
\end{equation}
Indeed, choose $R$ so that all the sets lie in $B(0,R/2)$. Then $\gamma(E_n)\leq R/2$, and the circle $|z|=R$ lies in every complement. Along a subsequence realizing the upper limit, choose admissible functions $g_n$ with real $g_n'(\infty)\geq\gamma(E_n)-1/n$. Every compact subset of $\widehat\C\setminus E$ is eventually disjoint from $E_n$. Montel's theorem and a diagonal argument give a further subsequence converging locally uniformly there to an admissible function $g$. The coefficient formula
\[
 g_n'(\infty)=\frac{1}{2\pi i}\int_{|z|=R}g_n(z)\,dz
\]
and uniform convergence on this circle give $g_n'(\infty)\to g'(\infty)\leq\gamma(E)$, proving \eqref{eq:usc}.

For a finite complex measure $\nu$ of compact support, set
\[
 \CC\nu(z)=\int\frac{d\nu(w)}{z-w}.
\]
Whenever $|\nu|(B(z,r))\leq Ar^s$ for some $s>1$, this integral converges absolutely at every point. Its derivative at infinity is $\nu(\C)$.

\begin{lemma}\label{lem:transport}
Let $E\subset\C$ be compact, let $\nu$ be a finite complex measure supported on $E$, and let $h:E\to\C$ be continuous. Suppose that $1<s<2$, $A<\infty$, and
\begin{equation}\label{eq:growth}
 |\nu|(B(z,r))\leq Ar^s,\qquad
 (h_*|\nu|)(B(z,r))\leq Ar^s
 \quad(z\in\C,\ r>0).
\end{equation}
Put $\delta=\sup_{w\in E}|h(w)-w|$. The transforms of $\nu$ and $h_*\nu$ are bounded and continuous on $\C$, and
\begin{equation}\label{eq:transport}
 \|\CC(h_*\nu)-\CC\nu\|_{\infty,\C}
 \leq C_s A\delta^{s-1},
\end{equation}
where $C_s$ depends only on $s$.
\end{lemma}
\begin{proof}
If a positive measure $\sigma$ satisfies the growth bound in \eqref{eq:growth}, decomposition into the annuli of radii $2^{-j}r$ gives
\begin{equation}\label{eq:near}
 \int_{|z-w|<r}\frac{d\sigma(w)}{|z-w|}
 \leq\frac{2A}{1-2^{1-s}}r^{s-1}.
\end{equation}
Decomposition into the annuli of radii $2^jr$ gives
\begin{equation}\label{eq:far}
 \int_{|z-w|\geq r}\frac{d\sigma(w)}{|z-w|^2}
 \leq\frac{2^sA}{1-2^{s-2}}r^{s-2}.
\end{equation}
The first estimate, together with finiteness of the measure outside a unit ball, proves absolute convergence and boundedness. Replacing the Cauchy kernel inside a ball of radius $r$ by a continuous bounded kernel changes the transform by at most a constant times $Ar^{s-1}$. The resulting transforms are continuous, and converge uniformly as $r\downarrow0$. This proves continuity. The same reasoning applies to $h_*\nu$, since $|h_*\nu|\leq h_*|\nu|$.

For $\delta=0$ there is nothing to prove. Otherwise, fix $z$ and split the integral
\[
 \CC(h_*\nu)(z)-\CC\nu(z)
 =\int_E\left(\frac1{z-h(w)}-\frac1{z-w}\right)d\nu(w)
\]
into $N=\{w:|z-w|<2\delta\}$ and its complement. The absolute value of the contribution from $N$ is at most
\[
 \int_{|z-w|<2\delta}\frac{d|\nu|(w)}{|z-w|}
 +\int_{|z-u|<3\delta}\frac{d(h_*|\nu|)(u)}{|z-u|}
 \leq C_s A\delta^{s-1}.
\]
On $E\setminus N$ we have $|z-h(w)|\geq |z-w|/2$, so
\[
 \left|\frac1{z-h(w)}-\frac1{z-w}\right|
 \leq\frac{2\delta}{|z-w|^2}.
\]
Equation~\eqref{eq:far}, with $r=2\delta$, bounds the remaining integral by $C_s A\delta^{s-1}$. The constants are independent of $z$.
\end{proof}

Let $A(E)$ be the continuous functions on $\widehat\C$ holomorphic off the compact set $E$. The continuous analytic capacity $\alpha(E)$ is defined as $\gamma(E)$ with the additional requirement that the test functions belong to $A(E)$.

Suppose that $E\subset\C$ is compact with positive diameter. Let $\sigma$ be a finite positive measure supported on $E$, and suppose that there are constants $0<c\leq C<\infty$ such that
\begin{equation}\label{eq:regular}
 c r^s\leq\sigma(B(x,r))\leq C r^s
 \quad(x\in E,\ 0<r\leq\diam E),\qquad 1<s<2.
\end{equation}
Upper bounds for arbitrary centers and all radii follow after increasing $C$.

\begin{lemma}[A consequence of classical approximation]\label{lem:alphagamma}
Under \eqref{eq:regular}, $\alpha(E)=\gamma(E)$.
\end{lemma}
\begin{proof}
For $x\in E$ and small $r>0$, restrict $\sigma$ to $F=E\cap\overline{B(x,r/2)}$ and call the resulting measure $\mu$. It has mass at least $c(r/2)^s$. The near-kernel estimate \eqref{eq:near}, and a separate estimate for points outside $B(x,2r)$, give
\[
 \|\CC\mu\|_\infty\leq C' r^{s-1}.
\]
This transform is continuous and holomorphic off $F$. Normalization therefore gives $\alpha(F)\geq c' r$. Here and below constants are uniform in $x,r$.

For arbitrary sets capacities are interpreted as suprema over compact subsets. Since $\gamma(E\cap B(x,r))\leq r$, we obtain
\[
 \gamma(E\cap B(x,r))\leq C''\alpha(E\cap B(x,2r)).
\]
The local capacity criterion of Gamelin--Garnett \cite{GG} implies that $A(E)$ is pointwise boundedly dense in $H^\infty(\widehat\C\setminus E)$; Davie's theorem \cite{Davie} makes the approximants norm-preserving. We use the statements in \cite[Theorems 1 and 2]{Uy}. Applying them to the Ahlfors function and integrating on a fixed circle enclosing $E$ proves $\alpha(E)\geq\gamma(E)$. The opposite inequality follows from the definitions. Notice that $E$ has empty interior, since \eqref{eq:regular} implies $\dim_H E=s<2$, so that the continuous extensions in these theorems agree with $A(E)$.
\end{proof}

\begin{lemma}[Consequence of Garnett's approximation criterion]\label{lem:approximation}
Under \eqref{eq:regular}, every $f\in A(E)$ with $f(\infty)=0$ is a uniform limit on $\widehat\C$ of transforms $\CC\nu$, where $\nu$ is a finite complex measure supported on $E$ and
\[
 |\nu|(B(z,r))\leq A_\nu r^s\quad(z\in\C,\ r>0).
\]
The constant $A_\nu$ may depend on the approximant.
\end{lemma}
\begin{proof}
Take $h(r)=r^s$. In the notation of \cite[Chapter~V, \S1]{Garnett}, $B_h(F)$ is the uniform closed linear span on the sphere of constants and Cauchy transforms of measures supported on compact subsets of $F$ with variation of growth $O(h(r))$. His integrability condition at zero holds since $s>1$. Write $\gamma_h(F)$ for the supremum of $|g'(\infty)|$ over the unit ball of $B_h(F)$.

Fix $x\in E$ and $0<r<\diam E$. For $F=E\cap\overline{B(x,r/2)}$, the restricted measure in the proof of Lemma~\ref{lem:alphagamma} has mass at least $c(r/2)^s$ and transform norm at most $C' r^{s-1}$. Its normalized transform belongs to the unit ball of $B_h(F)$, so $\gamma_h(E\cap B(x,r))\geq c' r$. On the other hand $\alpha(E\cap B(x,r))\leq r$. These bounds give condition~(c) of \cite[Chapter~V, Theorem~2.5, p.~114]{Garnett}, even with the same disk on both sides. The implication (c)$\Rightarrow$(a) gives $A(E)=B_h(E)$ in our notation.

Thus $f$ is a uniform limit of functions $c_n+\CC\nu_n$. Here each finite linear combination of admissible transforms is a single transform, and its measure still has $s$-growth with a constant depending on $n$. Evaluation at infinity gives $c_n\to f(\infty)=0$. Subtracting $c_n$ proves the assertion.
\end{proof}

\begin{proof}[Proof of Theorem~\ref{thm:regular-motion}]
The extended $\lambda$-lemma gives quasiconformal extensions whose dilatations tend to one; see \cite[Theorems 1.1 and 3.3]{RYA}. The local H\"older theorem for normalized quasiconformal maps \cite{LV} implies that, for every fixed $0<\beta<1$ and all sufficiently small $\lambda$,
\begin{equation}\label{eq:inverse-holder}
 |x-y|\leq L_\beta|h_\lambda(x)-h_\lambda(y)|^\beta\quad(x,y\in E),
\end{equation}
with $L_\beta$ independent of $\lambda$. To apply the normalized estimate, fix two distinct points of $E$ and normalize their images by an affine map; these affine maps and their inverses have uniformly bounded coefficients near $0$. Joint continuity gives
\[
 \delta_\lambda:=\sup_{x\in E}|h_\lambda(x)-x|\longrightarrow0.
\]
Thus \eqref{eq:usc} gives the upper bound for the limit.

Fix $\varepsilon>0$. By Lemma~\ref{lem:alphagamma}, take a continuous almost extremal function for $\gamma(E)$. It may be taken to vanish at infinity: a disk automorphism sending its value there to zero does not decrease the derivative's modulus. Lemma~\ref{lem:approximation}, followed by normalization, gives a finite complex measure $\nu$ supported on $E$ such that
\[
 |\nu|(B(z,r))\leq A r^s,\quad
 \|\CC\nu\|_\infty\leq1,\quad
 |\nu(\C)|\geq\gamma(E)-\varepsilon.
\]
Here convergence of the coefficients at infinity follows by integration on a fixed circle, and $A$ may depend on $\varepsilon$.

Choose $\beta=(s+1)/(2s)$, so that $1/s<\beta<1$ and $t=\beta s=(s+1)/2\in(1,s)$. If $B(z,r)$ meets $h_\lambda(E)$, choose $y_0\in E$ whose image lies in that ball. By \eqref{eq:inverse-holder}, its inverse image is contained in $B(y_0,L_\beta(2r)^\beta)$. Therefore
\[
 (h_{\lambda*}|\nu|)(B(z,r))\leq A L_\beta^s2^t r^t.
\]
The source measure also has a global $t$-growth bound: use $r^s\leq r^t$ for $r\leq1$ and its total mass for $r>1$. Lemma~\ref{lem:transport}, with exponent $t$, gives
\[
 \|\CC(h_{\lambda*}\nu)\|_\infty
 \leq1+C_t A'\delta_\lambda^{t-1},
\]
where $A'$ is independent of $\lambda$. Its derivative at infinity is $\nu(\C)$. Normalization yields
\[
 \liminf_{\lambda\to0}\gamma(h_\lambda(E))
 \geq|\nu(\C)|\geq\gamma(E)-\varepsilon.
\]
Let $\varepsilon\downarrow0$.
\end{proof}

\begin{remark}\label{rem:endpoint}
The regularity inequalities in \eqref{eq:regular} also make sense for $s=1$, but Lemma~\ref{lem:alphagamma} then fails: the unit circle is $1$-Ahlfors regular and has $\alpha(\partial\mathbb D)=0$ and $\gamma(\partial\mathbb D)=1$. Indeed, a continuous function holomorphic on both sides of the circle extends across it by Morera's theorem, whereas the function equal to $1/z$ outside the disk and zero inside is admissible for analytic capacity. Monotonicity and the capacity of the closed unit disk give the reverse bound. The proof of Theorem~\ref{thm:regular-motion} also needs $\beta s>1$, which is unavailable at $s=1$. These observations limit the present argument; they do not exclude continuity for particular $1$-regular sets.
\end{remark}

\section{Finite-length Julia sets and radial points}\label{sec:radial}

Throughout this section, $f$ has degree at least two and its Julia set $J$ is a compact subset of $\C$ in the chosen coordinate. We use complete invariance,
\[
 f^{-1}(J)=J=f(J),
\]
and two standard facts about rational dynamics: there are infinitely many repelling periodic orbits, and $f|_J$ is topologically exact. The latter means that, for every nonempty relatively open set $V\subset J$, some iterate satisfies $f^N(V)=J$; then $f^n(V)=J$ for all $n\geq N$. These facts follow from the usual Julia-set theory and its blowing-up property; see \cite{Milnor}.

\begin{lemma}\label{lem:support}
If $0<\HH^1(J)<\infty$, then $\mu:=\HH^1\!\restriction J$ has support $J$.
\end{lemma}

\begin{proof}
Let $V$ be a nonempty relatively open subset of $J$, and choose $N$ with $f^N(V)=J$. The rational map $f^N$ is smooth on the compact sphere and hence Lipschitz in the spherical metric. If $\HH^1(V)=0$, its image has zero spherical length and therefore zero Euclidean length in our coordinate. This contradicts $\HH^1(J)>0$. Thus $\mu(V)>0$. The same image estimate gives a useful distinction at infinite length: if even one nonempty relatively open subset of $J$ has finite length, then $J$ itself has finite length. Indeed, the spherical length of $f^N(V)=J$ is at most the Lipschitz constant of $f^N$ times the spherical length of $V$, and the two metrics are comparable on $J$.
\end{proof}

\begin{lemma}\label{lem:branches}
If $x\in J_{\mathrm{rad}}(f)$, then there are $\rho>0$, integers $n_k\to\infty$, points $y_k=f^{n_k}(x)\to y\in J$, and plane-valued univalent inverse branches $g_k$ of $f^{n_k}$ on $B(y_k,4\rho)$, such that $g_k(y_k)=x$ and
\begin{equation}\label{eq:scale}
 a_k:=|g_k'(y_k)|\longrightarrow0.
\end{equation}
For $|z-y_k|\leq2\rho$, these branches satisfy
\begin{equation}\label{eq:koebe}
 |g_k(z)-x|\leq8\rho a_k,
 \qquad \frac4{27}a_k\leq|g_k'(z)|\leq12a_k.
\end{equation}
\end{lemma}

\begin{proof}
Take the inverse branches in the definition of radiality and pass to a subsequence with $y_k\to y$. Choose three distinct repelling periodic orbits which do not contain $y$, and one point $p_j$ on each, $j=1,2,3$. Choose a small disk $D$ about $y$ whose closure avoids all three orbits and is contained in the spherical domains of these inverse branches for all sufficiently large $k$.

On $D$ each $g_k$ omits $p_1,p_2,p_3$: otherwise $g_k(z)=p_j$ would imply $z=f^{n_k}(p_j)$, contrary to the choice of $D$. Montel's theorem gives a subsequence converging locally uniformly in the spherical metric to a meromorphic map $g$ or a constant. Local uniform convergence at the moving points $y_k$ gives $g(y)=x$. A nonconstant limit of univalent maps is univalent. If $g$ were nonconstant, choose a disk $D'\Subset D$ about $y$ such that $g$ is finite and biholomorphic on a neighborhood of $\overline{D'}$. Choose a disk $W$ about $x$ with $\overline W\subset g(D')$. On a neighborhood of $\overline{D'}$, spherical convergence to the finite function $g$ implies that the $g_k$ are eventually holomorphic and converge uniformly in the Euclidean metric. Since
\[
 \delta:=\dist\bigl(\overline W,g(\partial D')\bigr)>0,
\]
we have $|g_k-g|<\delta$ on $\partial D'$ for large $k$. For each $w\in W$, Rouch\'e's theorem applied to $g-w$ and $g_k-w$ gives a solution of $g_k(z)=w$ in $D'$. Hence $W\subset g_k(D')$. Consequently,
\[
 f^{n_k}(W\cap J)\subset D'\cap J.
\]
Topological exactness makes the left side equal to $J$ for all sufficiently large $k$, whereas $D'$ omits the selected periodic points. This is a contradiction. Hence $g\equiv x$.

Since $x$ is finite, on each smaller compact disk the $g_k$ are eventually pole-free and converge to $x$ in the Euclidean metric. Choose $\rho>0$ so small that $\overline{B(y,8\rho)}\subset D$. After discarding finitely many terms, $|y_k-y|<\rho/2$, and $g_k$ is plane-valued and univalent on $B(y_k,4\rho)$. Cauchy's formula gives locally uniform convergence of $g_k'$ to zero, and hence \eqref{eq:scale}. The derivatives at $y_k$ are nonzero by univalence.

Apply the Koebe growth and distortion theorems \cite[Section 2.3]{Duren} to
\[
 G_k(\zeta):=
 \frac{g_k(y_k+4\rho\zeta)-x}{4\rho\,g_k'(y_k)},
 \qquad |\zeta|<1.
\]
For $|\zeta|\leq1/2$ they give $|G_k(\zeta)|\leq2$ and
\[
 \frac4{27}\leq|G_k'(\zeta)|\leq12.
\]
Rescaling proves \eqref{eq:koebe}.
\end{proof}

We next choose a radial density point on a rectifiable part of $J$. Throughout the argument, $\mu=\HH^1\!\restriction J$.

\begin{lemma}\label{lem:density}
Suppose that $0<\HH^1(J)<\infty$ and that $\HH^1(J_{\mathrm{rad}}(f)\cap E)>0$ for some countably $1$-rectifiable set $E$. There are a compact embedded regular $C^1$ arc $\Gamma$, a point $x\in J\cap\Gamma\cap J_{\mathrm{rad}}(f)$ in the interior of the arc, and a line $L$ through $0$, such that
\begin{equation}\label{eq:remainder}
 \mu(B(x,r)\setminus\Gamma)=o(r)
 \qquad(r\downarrow0),
\end{equation}
and
\begin{equation}\label{eq:tangent}
 \sup_{w\in\Gamma\cap B(x,r)}\dist(w,x+L)=o(r).
\end{equation}
\end{lemma}

\begin{proof}
Countably rectifiable sets can, up to an $\HH^1$-null set, be covered by countably many regular $C^1$ curve pieces. Exhausting these pieces by compact embedded subarcs, choose $\Gamma$ with $\HH^1(J_{\mathrm{rad}}(f)\cap E\cap\Gamma)>0$; see \cite[Chapter 15]{Mattila} and \cite{MattilaSurvey}. The upper-density theorem for finite Hausdorff measure gives
\[
 \limsup_{r\downarrow0}\frac{\mu(B(x,r))}{r}<\infty
 \quad\text{for }\mu\text{-almost every }x.
\]
The differentiation theorem for finite Radon measures gives
\[
 \frac{\mu(B(x,r)\setminus\Gamma)}{\mu(B(x,r))}\longrightarrow0
 \quad\text{for }\mu\text{-almost every }x\in\Gamma;
\]
see \cite{Mattila}. The exceptional sets in these two assertions are $\mu$-null. Since $\HH^1(J_{\mathrm{rad}}(f)\cap E\cap\Gamma)>0$ and the endpoints of $\Gamma$ have zero length, we can choose an interior point $x$ in this intersection at which both assertions hold. Their combination gives \eqref{eq:remainder}. Let $x+L$ be the tangent to $\Gamma$ at $x$. Compact embeddedness ensures that all points of $\Gamma$ sufficiently near $x$ lie in one local chart, and differentiability there gives \eqref{eq:tangent}.
\end{proof}

\begin{lemma}\label{lem:analytic}
Under the hypotheses of Lemma~\ref{lem:density}, a nonempty relatively open subset of $J$ is contained in a regular real-analytic arc.
\end{lemma}

\begin{proof}
Choose $x,\Gamma,L$ as in Lemma~\ref{lem:density} and use the branches of Lemma~\ref{lem:branches}. On the common disk $D=B(y,\rho)$, set
\[
 h_k(z):=\frac{g_k(z)-x}{a_k}.
\]
By \eqref{eq:koebe}, these functions are bounded by $8\rho$. Passing to a subsequence, they converge locally uniformly on $D$ to a holomorphic function $h$, and their derivatives converge locally uniformly as well \cite{Ahlfors}. On a fixed closed subdisk containing $y$ and all sufficiently late $y_k$, these convergences imply
\[
 h(y)=\lim_k h_k(y_k)=0,
 \qquad |h'(y)|=\lim_k|h_k'(y_k)|=1.
\]
Choose a smaller disk $D_0$ centered at $y$, with $\overline{D_0}\subset D$, so that $|h'(z)-h'(y)|<1/4$ on $D_0$. For all sufficiently large $k$,
\[
 |h_k'(z)-h'(y)|<\tfrac12\qquad(z\in D_0).
\]
For $u,v\in D_0$, integration along the segment joining them gives
\[
 \bigl|h_k(v)-h_k(u)-h'(y)(v-u)\bigr|
 \leq\tfrac12|v-u|.
\]
Since $|h'(y)|=1$, it follows that
\begin{equation}\label{eq:lower-lipschitz}
 |h_k(u)-h_k(v)|\geq\tfrac12|u-v|
 \qquad(u,v\in D_0).
\end{equation}

We claim that $h(J\cap D_0)\subset L$. If not, choose $z_0\in J\cap D_0$ with $h(z_0)\notin L$, and a disk $B$ about $z_0$ such that $\overline B\subset D_0$ and
\[
 \dist(h(z),L)\geq\eta>0\qquad(z\in\overline B).
\]
Put $A=J\cap B$. Lemma~\ref{lem:support} gives $\mu(A)>0$. For large $k$, local uniform convergence gives $\dist(h_k(z),L)\geq\eta/2$ on $B$, while \eqref{eq:koebe} gives $g_k(B)\subset B(x,16\rho a_k)$. Since $a_k$ is positive real,
\[
 \dist(g_k(z),x+L)=a_k\dist(h_k(z),L)\geq\eta a_k/2
 \qquad(z\in B).
\]
Equation~\eqref{eq:tangent} shows that these points do not belong to $\Gamma$ for large $k$. Complete invariance therefore gives
\[
 g_k(A)\subset (J\setminus\Gamma)\cap B(x,16\rho a_k).
\]
By \eqref{eq:remainder}, this implies $\mu(g_k(A))=o(a_k)$.

On the other hand, \eqref{eq:lower-lipschitz} makes the inverse of $g_k|_A$ Lipschitz with constant at most $2/a_k$. The elementary Hausdorff-measure inequality for Lipschitz maps gives
\begin{equation}\label{eq:mass-contradiction}
 \mu(g_k(A))=\HH^1(g_k(A))
 \geq\frac{a_k}{2}\HH^1(A)=\frac{a_k}{2}\mu(A),
\end{equation}
contradicting $\mu(A)>0$. This proves the claim.

Finally, choose a neighborhood $W\subset D_0$ of $y$ on which $h$ is biholomorphic, and a disk $V$ centered at $0$ with $\overline V\subset h(W)$. With $U=(h|_W)^{-1}(V)$, the set $J\cap U$ is nonempty, relatively open in $J$, and contained in the regular real-analytic arc $(h|_W)^{-1}(V\cap L)$.
\end{proof}

\begin{proof}[Proof of Theorem~\ref{thm:radial-part}]
If \eqref{eq:radial-unrectifiable} fails, Lemmas~\ref{lem:density} and~\ref{lem:analytic} give a nonempty relatively open subset of $J$ contained in a regular real-analytic arc. The rigidity theorem \cite[Theorem 2]{BE} implies that $J$ lies in a generalized circle, a contradiction.
\end{proof}

\begin{proof}[Proof of Corollary~\ref{thm:char}]
The equivalence of (a) and (b) is \eqref{eq:david}. Since $J$ has positive length and generalized circles are countably rectifiable, (b) implies (c). If (c) holds, Theorem~\ref{thm:radial-part} makes the radial part purely $1$-unrectifiable. The non-radial part has zero length, so $J$ itself is purely $1$-unrectifiable, proving (b).
\end{proof}

If $J$ has finite positive length and is contained in no generalized circle, Theorem~\ref{thm:radial-part} places its rectifiable part in $J\setminus J_{\mathrm{rad}}$ up to a null set. In particular, positive capacity forces this non-radial rectifiable part to have positive length, by \eqref{eq:david}.

\begin{proof}[Proof of Corollary~\ref{cor:ncp}]
Put $h=\dim_H J=1$. Theorem~4.6(a) of \cite{U} gives $\HH^1(J)<\infty$, and part~(b), which applies when $h\geq1$, gives $\HH^1(J)>0$. Let $C_J$ be the set of critical points in $J$, and let $P$ be the set of parabolic periodic points. By \cite[Theorem 4.2 and the preceding discussion]{U},
\[
 J\setminus\bigcup_{n\geq0}f^{-n}(C_J\cup P)
 \subset J_{\mathrm{rad}}(f).
\]
The excluded set is countable and hence has zero length. Lemma~\ref{lem:branches} supplies the shrinking branches, so \eqref{eq:radial-assumptions} holds and Corollary~\ref{thm:char} applies.

Hyperbolic maps have no critical points in $J$. For a geometrically finite map, meaning that the closure of the forward critical orbits meets $J$ in a finite set, every critical point in $J$ is preperiodic. Such a critical point cannot be periodic, since a periodic critical point lies in a superattracting cycle in the Fatou set. It is therefore non-recurrent. This includes subhyperbolic maps, the geometrically finite maps without parabolic cycles.
\end{proof}

\section{Cantor Julia sets and escaping polynomials}\label{sec:cantor}

\begin{lemma}\label{lem:circle}
There is no Cantor Julia set $J$ contained in a generalized circle for which
\[
 0<\HH^1(J)<\infty,
 \qquad \HH^1(J\setminus J_{\mathrm{rad}}(f))=0.
\]
\end{lemma}

\begin{proof}
Suppose such a set exists. Choose a point of the containing generalized circle outside $J$, and a M\"obius transformation sending the circle to $\R\cup\{\infty\}$ and that point to infinity. Conjugating $f$ accordingly, we may assume that $J$ is a bounded Cantor subset of $\R$. Radiality is preserved by M\"obius conjugacy, as follows directly from its spherical inverse-branch definition.

Since $f(J)=J\subset\R$, the rational maps $f(z)$ and $\overline{f(\overline z)}$ agree at every point of $J$. There are no poles on $J$, because $\infty\notin J$. The identity theorem implies
\[
 f(\overline z)=\overline{f(z)}.
\]
Choose a Lebesgue density point $x$ of $J$ which is radial. Apply Lemma~\ref{lem:branches}, with $y_k=f^{n_k}(x)\to y\in J$ and $a_k\to0$. Since $J$ is nowhere dense in $\R$, choose a nonempty open interval $I$ such that
\[
 \overline I\subset(y-\rho/2,y+\rho/2)\setminus J.
\]
For all sufficiently large $k$, it lies in $(y_k-\rho,y_k+\rho)$.

The reflected map $z\mapsto\overline{g_k(\overline z)}$ is an inverse branch of $f^{n_k}$ on $B(y_k,4\rho)$ taking $y_k$ to $x$. Uniqueness of the local inverse, followed by the identity theorem, shows that it equals $g_k$. Thus $g_k$ is real on the real diameter, with nonzero derivative of constant sign there. By \eqref{eq:koebe},
\[
 |g_k(I)|=\int_I|g_k'(t)|\,dt\geq\frac4{27}a_k|I|,
 \qquad g_k(I)\subset(x-9\rho a_k,x+9\rho a_k).
\]
Moreover $g_k(I)\cap J=\varnothing$, since otherwise forward invariance would give a point of $I\cap J$. It follows that
\[
 \frac{|(x-9\rho a_k,x+9\rho a_k)\setminus J|}{18\rho a_k}
 \geq\frac{2|I|}{243\rho}>0.
\]
This contradicts the density of $J$ at $x$, since $a_k\to0$.
\end{proof}

Recall that, for compact plane sets $E$, $\dim_H E<1$ implies $\gamma(E)=0$, whereas $\dim_H E>1$ implies $\gamma(E)>0$; see \cite{Tolsa,YounsiRem}. The latter implication follows by taking the Cauchy transform of a Frostman measure of exponent $s>1$: the growth bound makes the transform bounded, and its derivative at infinity is the positive total mass.

\begin{proof}[Proof of Theorem~\ref{thm:cantor}]
By the preceding dimension estimates, only dimension one remains. In that case the proof of Corollary~\ref{cor:ncp} gives \eqref{eq:radial-assumptions}. Lemma~\ref{lem:circle} excludes containment in a generalized circle. Corollary~\ref{thm:char} then gives pure unrectifiability and zero capacity.
\end{proof}

By contraposition, if $\dim_H J(f)=1$ and $\gamma(J(f))>0$, then $J(f)$ contains a recurrent critical point whenever it is a Cantor set or is contained in no generalized circle. Indeed, otherwise $f$ would be NCP, contrary to Theorem~\ref{thm:cantor} or Corollary~\ref{cor:ncp}. No finite-length assumption is needed for this consequence.

\begin{proof}[Proof of Corollary~\ref{cor:polynomials}]
If all finite critical points of a polynomial escape, it is hyperbolic and its Julia set is a Cantor set; see \cite{Milnor}. Theorem~\ref{thm:cantor} applies. For $f_{d,c}(z)=z^d+c$ with $c\notin M_d$, the only finite critical point is $0$, counted with multiplicity $d-1$. This also gives the unicritical assertion, including the quadratic case $c\notin M$.
\end{proof}

\begin{remark}\label{rem:sharp}
The Cantor assumption cannot be omitted from Theorem~\ref{thm:cantor}. For every $d\geq2$, the map $z\mapsto z^d$ is hyperbolic and has the unit circle as its Julia set, with Hausdorff dimension one and analytic capacity one. The map $z\mapsto z^2-2$ is subhyperbolic: its critical orbit is $0\mapsto-2\mapsto2\mapsto2$, and its Julia set is $[-2,2]$, again of dimension one and capacity one. Both examples lie in the generalized-circle alternative of Corollary~\ref{cor:ncp}. The second also shows that $c\notin M$ in Corollary~\ref{cor:polynomials} cannot be replaced by $c\notin\operatorname{int}M$.
\end{remark}

In particular, the escaping quadratic Julia sets of dimension one in \cite[Section 4(2)]{RYA} are purely $1$-unrectifiable and have zero capacity. This answers \cite[Question 4.1]{RYA} negatively.

\begin{proof}[Proof of Theorem~\ref{cor:continuity}]
Fix $c_0\notin M_d$ and put $s=\dim_H J_{d,c_0}$. On a small parameter disk about $c_0$, the Julia sets move holomorphically by hyperbolic stability \cite{MSS}; adjoin infinity as a fixed point of this motion. They therefore vary continuously in Hausdorff distance. If $s\leq1$, Corollary~\ref{cor:polynomials} gives $\gamma(J_{d,c_0})=0$, and \eqref{eq:usc} proves continuity. If $s>1$, the base Julia set is $s$-Ahlfors regular by \cite[Theorem 2.3]{U}, and $s<2$ by \cite[Theorem 4.7]{U}. Theorem~\ref{thm:regular-motion} applies.
\end{proof}

The same argument applies locally to a holomorphic family of hyperbolic rational maps with Cantor Julia sets, provided their capacities are computed in a common plane coordinate with infinity in the Fatou set. At dimension one the Cantor criterion is essential; regularity alone does not handle that endpoint.

\medskip
\noindent{\bf Formal verification.}
The attached \textattachfile[description={Lean 4 proof source}]{julia_capacity_22.lean}{{\color{blue}Lean proof source}} checks six deductions. In Section~\ref{sec:radial} these are the persistence of a covering iterate, the contradiction in Lemma~\ref{lem:branches}, the transfer of smallness in Lemma~\ref{lem:support}, and the null-set argument in Corollary~\ref{thm:char}. The other two checks concern the sequential limits at zero capacity in Theorem~\ref{cor:continuity} and at positive capacity in Theorem~\ref{thm:regular-motion}. The latter uses the near-extremal lower bounds as hypotheses. The companion archive contains the source, the pinned toolchain and its check log. The integral estimates and Garnett's approximation theorem are used in the written proofs.

\medskip
\noindent{\bf Acknowledgments}

The author used ChatGPT to assist with drafting and revising the exposition, developing and checking arguments, and preparing the supplementary Lean file. The author is responsible for the mathematical content and the final version of the manuscript.

\medskip
\begin{samepage}
\noindent{\bf Competing Interests}

The author declares no competing interests.
\end{samepage}

\end{document}